\documentclass[10pt,a4paper]{article}

\usepackage{amsmath,amsfonts,amssymb}
\usepackage{bbm}
\usepackage{cases}

\usepackage{subcaption}
\usepackage{kotex}

\usepackage{xcolor}
\usepackage{graphicx}
\usepackage{ulem}

\allowdisplaybreaks

\newtheorem{defn}{Definition}[section]
\newtheorem{theo}[defn]{Theorem}

\newtheorem{prop}[defn]{Proposition}

\newtheorem{rem}[defn]{Remark}
\newtheorem{exam}[defn]{Example}

\newenvironment{proof}{{\bf Proof }}{{\vskip 0.1cm \hfill$\Box$}}

\begin{document}

\noindent
{\Large \bf A note on the existence, regularity, and uniqueness of \\
infinitesimally invariant measures}
\\\ \\
\bigskip
\noindent
{\bf Haesung Lee}  \\
\noindent
{\bf Abstract.}
In this note, we review selected results on the existence, regularity, and
uniqueness of infinitesimally invariant measures for second-order elliptic partial
differential operators. We also discuss recent local Sobolev regularity results for
stationary Fokker-Planck equations with rough coefficients. Finally, based on these
regularity results and recurrence of the associated Hunt process, we obtain an
additional uniqueness result for infinitesimally invariant measures under suitable
local integrability assumptions.
\\\ \\
\noindent
{Mathematics Subject Classification (2020): {Primary: 35Q84, 60J35, Secondary: 35B65, 47D07, 60J60}}\\

\noindent
{Keywords: Infinitesimally invariant measures, recurrence, semigroups, existence, regularity, uniqueness}
\section{Introduction} \label{sec1}
\emergencystretch=2.5em
In this note, we review selected results concerning the existence, regularity, and
uniqueness of infinitesimally invariant measures for second-order elliptic partial
differential operators on $\mathbb{R}^d$ of the form
\begin{equation}\label{dfoperator}
  Lf=\frac12\sum_{i,j=1}^d a_{ij}\partial_i\partial_j f+\langle \mathbf{G},\nabla
    f\rangle,\qquad f\in C_0^\infty(\mathbb{R}^d),
\end{equation}
where $A=(a_{ij})_{1\leq i,j\leq d}$ is a symmetric diffusion matrix of functions
and $\mathbf{G}=(g_1,\ldots,g_d)$ is a measurable vector field. A nonzero locally
finite positive measure $\nu$ on $\mathbb{R}^d$ is called an infinitesimally
invariant measure for $(L,C_0^\infty(\mathbb{R}^d))$ if $Lf\in
L^1_{loc}(\mathbb{R}^d,\nu)$ for every $f\in C_0^\infty(\mathbb{R}^d)$ and
\begin{equation}\label{infinitesimalinv}
  \int_{\mathbb{R}^d}Lf\,d\nu=0 \qquad
  \text{for all }f\in C_0^\infty(\mathbb{R}^d).
\end{equation}
We write this relation as $L^*\nu=0$, understood as a notational convention. Thus,
infinitesimally invariant measures are precisely positive measure-valued solutions
of the stationary Fokker-Planck equation associated with $L$. The existence and
regularity of such measure-valued solutions have been studied extensively (see the
foundational works \cite{BKR01,BKR09,BRS12,BKRS15}
and the more recent developments \cite{BS17,BRS23,BRS23b,BS25}).\\\ \\
\noindent\textbf{Existence of infinitesimally invariant measures:}
The first fundamental problem is to establish, under suitable local conditions on
the coefficients, the existence of a positive measure $\mu$ satisfying the
stationary Fokker-Planck equation $L^*\mu=0$. This equation is meaningful
independently of whether a Markov process
associated with $L$ has already been constructed. Once $L$ is realized as the
generator of a diffusion semigroup, however, it becomes natural to compare
infinitesimal invariance with invariance in the probabilistic sense. Suppose that
$\sigma$ is a $d \times d$ matrix of functions with $A=\sigma\sigma^T$ and that the
It\^o-stochastic differential equation
\begin{equation}\label{itosde}
  dX_t^x=\mathbf{G}(X_t^x)\,dt+\sigma(X_t^x)\,dW_t, \qquad X_0^x=x,
\end{equation}
gives rise to a Markov transition semigroup $(P_t)_{t>0}$. A
positive measure $\mu$ is called an invariant measure for $(P_t)_{t>0}$ if
\begin{equation}\label{defninvaria}
  \int_{\mathbb{R}^d}P_tf\,d\mu=\int_{\mathbb{R}^d}f\,d\mu,
\end{equation}
for every $t>0$ and every nonnegative bounded Borel function $f$. Under the
hypotheses of Proposition~\ref{propinfinites}, every invariant measure for
$(P_t)_{t>0}$ is an infinitesimally invariant measure for
$(L,C_0^\infty(\mathbb{R}^d))$.\\
The converse is neither automatic nor valid without additional assumptions (cf.
\cite{BK93}). Indeed, the identity $L^*\mu=0$ describes only the action of $L$ on
the test function space $C_0^\infty(\mathbb{R}^d)$. By itself, it neither selects a
unique closed Markovian realization of $L$ nor guarantees the conservativeness of an
associated semigroup. Starting from a measure $\mu$ satisfying $L^*\mu=0$, one must
first construct a suitable closed extension of $(L, C_0^{\infty}(\mathbb{R}^d))$ and
an associated sub-Markovian semigroup. In general, $\mu$ may be only a sub-invariant
measure for this semigroup. To obtain an invariant measure, one needs
$L^1$-uniqueness or conservativeness of an adjoint semigroup (see \cite[Remark 2.13,
Proposition 2.15]{LST22}).\\
In the reversible case, the construction of a semigroup is comparatively direct,
although its invariance still depends on conservativeness. For example, suppose that
$A=id$ and $\mu=\rho\,dx$, where $\rho\in H^{1,2}_{loc}(\mathbb{R}^d) \cap
L^\infty_{loc}(\mathbb{R}^d)$ and $\rho$ is locally bounded away from zero, i.e. for
every open ball $B\subset\mathbb{R}^d$, there exists a constant $c_B>0$ such that
\begin{equation}\label{bddbelow}
  \rho(x)\geq c_B \quad\text{for a.e. }x\in B.
\end{equation}
If
$\mathbf{G}=\frac12\nabla\ln\rho$, then
$Lf=\frac{1}{2\rho}\operatorname{div}(\rho\nabla f)$, and hence $L$ is symmetric in
$L^2(\mathbb{R}^d,\mu)$ and $L^*\mu=0$. The associated Dirichlet form yields a
$\mu$-symmetric sub-Markovian semigroup, and $\mu$ is an invariant measure for this
semigroup if and only if the semigroup is conservative. For instance, if
$\rho(x)=e^{\|x\|^4}$, then the corresponding Markov process is explosive, and hence
$\rho\,dx$ is not an invariant measure (see Example~\ref{ourexam}).\\
In \cite{St99}, W. Stannat constructed an $L^1$-closed extension of $(L,
C_0^{\infty}(\mathbb{R}^d))$ in the general non-symmetric setting, starting from the
a priori assumption that an infinitesimally invariant measure $\mu$ with suitable
regularity is given, and obtained a sub-Markovian $C_0$-semigroup of contractions on
$L^1(\mathbb{R}^d, \mu)$ using a Lumer-Phillips-type argument (cf. \cite{LT25}).
Building on this framework and exploiting elliptic and parabolic regularity theory,
G.~Trutnau and the present author constructed pointwise transition semigroups and
realized them by diffusion Hunt
processes under suitable local assumptions (see \cite{LT21a,LT21b,LT26}).\\
The classical Krylov-Bogoliubov procedure proceeds in the opposite direction (for
example, \cite{DPZ96}). Starting from an already constructed Markov process, it
establishes the existence of an invariant measure by applying a tightness argument
to the corresponding transition probabilities. More precisely, given a Markov
transition semigroup $(P_t)_{t>0}$ satisfying the weak Feller property, one
considers the time-averaged probability measures
\[
  \mu_T^x=\frac1T\int_0^T P_s(x,\cdot)\,ds, \qquad x\in\mathbb{R}^d,\quad T>0,
\]
where $P_s(x,\cdot)$ denotes the transition probability measure at time $s>0$
associated with $(P_t)_{t>0}$. If the family $(\mu_T^x)_{T>0}$ is tight, then the
Krylov-Bogoliubov theorem (\cite[Theorem 8.1.19]{LB07}) yields an invariant
probability measure as a weak limit of a suitable sequence $(\mu_{T_n}^x)_{n\geq1}$
with $T_n\to\infty$. For elliptic operators with rough coefficients, however, the
weak Feller property
\begin{equation}\label{clfeller}
  P_t\bigl(C_b(\mathbb{R}^d)\bigr) \subset C_b(\mathbb{R}^d) \quad \text{ for all
    $t>0$},
\end{equation}
required in the classical Krylov-Bogoliubov argument is not automatic. Under the
classical global Lipschitz and linear growth assumptions on the drift and diffusion
coefficients, \eqref{clfeller} follows from the continuous dependence of solutions
on their initial values (see \cite[Lemma~8.1.4]{Oks03}).\\
The existence of a positive measure $\mu$ satisfying $L^*\mu=0$ can be established
under suitable local conditions on the coefficients. More precisely, suppose that
$A=(a_{ij})_{1 \leq i,j \leq d}$ is symmetric and locally uniformly strictly
elliptic on $\mathbb{R}^d$ and
\begin{equation}\label{basicondi}
 a_{ij}\in H^{1,p}_{loc}(\mathbb{R}^d)\cap C(\mathbb{R}^d), \qquad
  \mathbf{G}\in L^p_{loc}(\mathbb{R}^d,\mathbb{R}^d), \qquad p \in (d, \infty), \;\; d
    \geq2.
\end{equation}
Under these
assumptions, Bogachev, R\"ockner, and Shaposhnikov \cite{BRS12} (cf. \cite{BKRS15})
proved the existence of a strictly positive density $\rho\in
H^{1,p}_{loc}(\mathbb{R}^d)\cap C(\mathbb{R}^d)$ such that $\mu=\rho\,dx$ satisfies
$L^*\mu=0$. Subsequent existence
results under more general assumptions on the coefficients were obtained in
\cite{LT21a,LST22}.\\\ \\
\noindent\textbf{Regularity of infinitesimally invariant measures:} A second
fundamental problem concerns the regularity of an arbitrary locally finite measure
$\nu$ satisfying $L^*\nu=0$. This may be
viewed as a measure-valued counterpart of classical elliptic regularity theory. In
the model case $L=\frac12\Delta$, Weyl's lemma (\cite{Weyl40})
implies that every such measure has a smooth density (cf. \cite[Corollary
2.2.1]{J13}). For a locally uniformly strictly elliptic divergence-form operator
$L=\operatorname{div}(A\nabla)$, if $a_{ij}\in H^{1,\infty}_{loc}(\mathbb{R}^d)$,
$\nu=h\,dx$, \;$h\in L^2_{loc}(\mathbb{R}^d)$,
then $h\in H^{1,2}_{loc}(\mathbb{R}^d)$ (see \cite{Frehse77}). Moreover, if $A$ is
locally uniformly strictly elliptic and the
diffusion and drift coefficients are smooth, then it is shown in \cite{Taylor81}
that every locally finite measure satisfying $L^*\nu=0$ possesses a smooth density.\\
A fundamental advance in the regularity theory of infinitesimally invariant measures
was made by Bogachev, Krylov, and R\"{o}ckner in \cite{BKR01}. More precisely,
suppose that $A$ is locally uniformly strictly elliptic and that \eqref{basicondi}
holds. Then every locally finite positive measure $\nu$ satisfying $L^*\nu=0$ is
absolutely continuous with respect to
Lebesgue measure. Writing $\nu=\rho\,dx$, one has $\rho\in
H^{1,p}_{loc}(\mathbb{R}^d) \cap C(\mathbb{R}^d)$. Thus, the result provides not
only the existence of a density but also its first-order Sobolev regularity. The
proof combines $H^{2,q}$-regularity (cf. \cite{CFL93}) for suitable auxiliary
Dirichlet problems with a duality argument and an iteration procedure that
successively improves the local integrability of the density based on the Sobolev
embedding.\\
Qualitative regularity can also be obtained under assumptions controlling the
oscillation of $A$. Suppose that $A$ is locally uniformly nondegenerate and, on
every ball, admits a modulus of continuity satisfying the Dini condition, and that
the lower-order coefficients belong locally to $L^p$ for some $p \in (d, \infty)$.
Then every locally finite signed measure $\nu$ satisfying $L^*\nu=0$ has a density
admitting a continuous version by \cite[Theorem~3.1]{BS17}. Moreover, it is shown in
\cite[Theorem~3.1]{BS17} that if $A$ is locally H\"older continuous, then the
density admits a locally H\"older
continuous version. For the equation without a zero-order term, if the drift is
locally bounded, then the continuous version of every nonzero nonnegative solution
satisfies a local Harnack inequality and is therefore locally bounded away from zero
(see \cite[Corollary~3.6]{BS17}). In particular, continuity and local uniform
nondegeneracy of $A$ alone do not guarantee even the local boundedness of
nonnegative solutions to the adjoint equation. Indeed, for every $d\geq2$, there
exists a continuous uniformly elliptic diffusion matrix for which the adjoint
equation admits a nonnegative solution that is not locally bounded (see \cite{B84}).\\
Based on Stannat's resolvent approximation method
\cite[Theorem~2.1]{St99}, a complementary approach to local Sobolev
regularity was developed in \cite{Lee23,Lee25,Lee26}. Rather than relying on the
classical duality argument, this method combines Dirichlet form techniques, elliptic
boundary value problems, and resolvent estimates. In the divergence-type setting
considered in \cite{Lee25}, an $L^2_{loc}$-density satisfying the stationary
Fokker-Planck equation is shown to belong to $H^{1,2}_{loc}$. The resolvent method
was further adapted in \cite{Lee26} to non-divergence form operators with
$L^2_{loc}$-drifts. In this setting, a locally bounded density is shown to belong to
$H^{1,2}_{loc}$ by approximating it with suitable localized resolvent expressions
and passing to a weak limit. Thus, the resolvent approach provides an alternative
route from the stationary Fokker-Planck equation to $H^{1,2}_{loc}$-Sobolev
regularity.\\\ \\
\noindent\textbf{Uniqueness of infinitesimally invariant measures:}
The third main problem is uniqueness. For a Harris recurrent Markov process, or more
generally for a Markov process restricted to an irreducible recurrent class, a
classical theorem of Az\'ema, Duflo, and Revuz \cite{ADR67} asserts that the
$\sigma$-finite invariant measure on that class is unique up to multiplication by a
positive constant. We also refer to \cite{S86} for related existence and uniqueness
results and to \cite{HL03} for the null recurrent setting. On the analytic side,
Bogachev, R\"ockner, and Stannat established criteria in \cite{BRS02} under which a
probability measure satisfying $L^*\mu=0$ is the unique probability solution of the
stationary Fokker-Planck equation. A more general uniqueness problem arises when one
considers arbitrary locally finite infinitesimally invariant measures rather than
only probability measures.\\
A systematic approach to the uniqueness of infinitesimally invariant measures was
developed in \cite{LT22} through the recurrence of the associated Hunt process.
Under the assumption that $A=(a_{ij})_{1\leq i,j\leq d}$ is symmetric and locally
uniformly strictly elliptic, together with the coefficient assumptions in
\eqref{basicondi}, if the semigroup associated with an infinitesimally invariant
measure $\mu$ is recurrent, then $\mu$ is unique, up to multiplication by a positive
constant, among locally finite infinitesimally invariant measures. The proof relies
on the independence of the pointwise stochastic dynamics from the choice of
reference measure, duality of the associated semigroups, and the rigidity of
excessive functions for recurrent and strictly irreducible Hunt processes (see also
\cite{GT18}). Thus, the uniqueness problem for the analytic equation $L^*\nu=0$
is closely linked to a global probabilistic property of the underlying diffusion
(see the details in Section~\ref{sec4}).\\\ \\
\noindent\textbf{Organization of the paper:}
The paper is organized as follows. In Section~\ref{sec2}, we begin with a Markov
process and an invariant measure given a priori, and explain how the associated
transition semigroup and its infinitesimal generator naturally lead to the notion of
an infinitesimally invariant measure. In Section~\ref{sec3}, we review the author's
recent Sobolev regularity results for infinitesimally invariant measures. In
Section~\ref{sec4}, we revisit the main ideas underlying the uniqueness of
infinitesimally invariant measures and present a new uniqueness result.

\section{Invariant measures}
\label{sec2}
Throughout this paper, we use the notation and conventions in \cite{LST22}. In this
section, we explain the relation between infinitesimal invariance for the
differential operator $(L,C_0^\infty(\mathbb{R}^d))$ defined by \eqref{dfoperator}
and invariance for a Markov transition semigroup. First, let $\sigma$ be a $d \times
d$ matrix of functions with $A=\sigma\sigma^T$ and assume that, for every
$x\in\mathbb{R}^d$, the It\^o-stochastic differential equation \eqref{itosde} admits
a weak solution whose laws $(\mathbb{P}_x)_{x\in\mathbb{R}^d}$ on
$C([0,\infty),\mathbb{R}^d)$ form a Markov family. Let $(X_t)_{t \geq 0}$ denote the
canonical process on this path space, that is,
\[
  X_t(\omega)=\omega(t), \qquad \omega \in C([0,\infty),\mathbb{R}^d).
\]
The corresponding transition semigroup is defined by
\[
  P_tg(x)=\mathbb{E}_x[g(X_t)], \qquad g\in\mathcal{B}_b(\mathbb{R}^d),
\]
where $\mathbb{E}_x$ denotes expectation with respect to $\mathbb{P}_x$. For $f\in
C_0^\infty(\mathbb{R}^d)$, applying It\^o's formula to \eqref{itosde} gives
\[
  f(X_t)-f(X_0)=\int_0^t \left\langle \sigma^T(X_s)\nabla f(X_s),dW_s
    \right\rangle+\int_0^tLf(X_s)\,ds.
\]
Under the corresponding integrability assumptions, taking expectations yields
Dynkin's formula
\begin{equation}\label{dynkinf}
  P_tf-f=\int_0^tP_sLf\,ds \quad \text{ for all $f \in C_0^{\infty}(\mathbb{R}^d)$}.
\end{equation}
The following proposition shows that, under a natural integrability condition, an
invariant measure is necessarily an infinitesimally invariant measure.

\begin{prop}\label{propinfinites}
Under the preceding assumptions, let $\mu$ be a nonzero locally finite
positive Borel measure that is an invariant measure for $(P_t)_{t>0}$ (see
\eqref{defninvaria}). Suppose that
\begin{equation}\label{intproper}
  Lf\in L^1(\mathbb{R}^d,\mu) \qquad \text{for every } f\in C_0^\infty(\mathbb{R}^d).
\end{equation}
Then $(P_t)_{t>0}$ extends to a strongly continuous positive contraction semigroup
on $L^1(\mathbb{R}^d,\mu)$. If $(\overline{L},D(\overline{L}))$ denotes its
generator, then
\begin{equation}\label{inclusionpr}
  C_0^\infty(\mathbb{R}^d) \subset D(\overline{L}), \qquad \overline{L}f=Lf \quad
    \text{ for every }
  f\in C_0^\infty(\mathbb{R}^d).
\end{equation}
Moreover,
\[
  \int_{\mathbb{R}^d}\overline{L}f\,d\mu=0 \qquad \text{for every } f \in
    D(\overline{L}).
\]
In particular, $\mu$ is infinitesimally invariant for $(L,C_0^\infty(\mathbb{R}^d))$
(see \eqref{infinitesimalinv}).
\end{prop}
\begin{proof}
By positivity of $(P_t)_{t>0}$ and invariance of $\mu$, we have
\[
  \begin{aligned}
    \|P_tg\|_{L^1(\mathbb{R}^d,\mu)} &= \int_{\mathbb{R}^d}|P_tg|\,d\mu \leq
    \int_{\mathbb{R}^d}P_t|g|\,d\mu=\int_{\mathbb{R}^d}|g|\,d\mu
  \end{aligned}
\]
for every bounded Borel function $g\in L^1(\mathbb{R}^d,\mu)$. Hence $(P_t)_{t>0}$
extends uniquely to a positive contraction semigroup on
$L^1(\mathbb{R}^d,\mu)$. For every $f\in C_0^\infty(\mathbb{R}^d)$, Dynkin's formula
\eqref{dynkinf} and \eqref{intproper} imply
\[
  \begin{aligned}
    \|P_tf-f\|_{L^1(\mathbb{R}^d,\mu)} &\leq \int_0^t
    \|P_sLf\|_{L^1(\mathbb{R}^d,\mu)}
    \,ds \leq t\|Lf\|_{L^1(\mathbb{R}^d,\mu)}.
  \end{aligned}
\]
It follows that $ \lim_{t\rightarrow0+} \|P_tf-f\|_{L^1(\mathbb{R}^d,\mu)}=0$ for
every $f\in C_0^\infty(\mathbb{R}^d)$. Since $C_0^\infty(\mathbb{R}^d)$ is dense in
$L^1(\mathbb{R}^d,\mu)$ and $(P_t)_{t>0}$ is contractive, a standard $3
\varepsilon$-argument shows that
$(P_t)_{t>0}$ is strongly continuous on $L^1(\mathbb{R}^d,\mu)$. We next prove
\eqref{inclusionpr}. Let $f\in C_0^\infty(\mathbb{R}^d)$. Dynkin's formula
\eqref{dynkinf} gives
\[
  \left\|\frac{P_tf-f}{t}-Lf \right\|_{L^1(\mathbb{R}^d,\mu)} \leq \frac1t\int_0^t
    \|P_sLf-Lf\|_{L^1(\mathbb{R}^d,\mu)}\,ds \longrightarrow0
\]
as $t\rightarrow0+$, by the strong continuity of $(P_t)_{t>0}$ on
$L^1(\mathbb{R}^d,\mu)$. Thus, $f\in D(\overline{L})$ and $\overline{L}f=Lf$,
proving \eqref{inclusionpr}. By truncation and the $L^1$-extension constructed
above, invariance of $\mu$ implies
\[
  \int_{\mathbb{R}^d}P_t g\,d\mu = \int_{\mathbb{R}^d}g \,d\mu \quad \text{ for every
    $g \in L^1(\mathbb{R}^d,\mu)$}.
\]
Hence, for $f \in D(\overline{L})$,
\[
  \begin{aligned}
    \int_{\mathbb{R}^d}\overline{L}f \,d\mu &= \lim_{t\rightarrow0+}
    \int_{\mathbb{R}^d} \frac{P_tf-f}{t}\,d\mu=0.
  \end{aligned}
\]
In particular, by \eqref{inclusionpr}, $\mu$ is infinitesimally invariant for
$(L,C_0^\infty(\mathbb{R}^d))$.
\end{proof}

\noindent
The converse direction is more delicate. Under the local ellipticity and regularity
assumptions considered in \cite{LST22}, a measure $\mu=\rho\,dx$ with strictly
positive density $\rho$ satisfying $L^*\mu=0$ can be used to construct a
sub-Markovian $C_0$-semigroup $(T_t^\mu)_{t>0}$ on $L^1(\mathbb{R}^d,\mu)$ (see
\cite[Theorem~2.5]{LST22}). Its pointwise regularization
(\cite[Theorem~2.31]{LST22}) is realized by a possibly explosive diffusion Hunt
process (\cite[Theorem~3.11]{LST22}) which solves \eqref{itosde} weakly up to its
lifetime (see \cite[Theorem~3.22]{LST22}). Nevertheless, the construction gives only
the sub-invariance of $\mu$. Invariance requires an additional global condition
preventing loss of mass, and it may fail when the associated diffusion explodes, as
in the following example.

\begin{exam}[\normalfont Infinitesimal invariance without invariance]
\label{ourexam} \rm
The following example shows that, even in the reversible setting, an infinitesimally
invariant measure need not be invariant for the associated semigroup.
Let $(L, C_0^{\infty}(\mathbb{R}^d))$ be defined as in \eqref{dfoperator}, where
$A=id$,\; $\mathbf{G}(x)=2\|x\|^2x$,\; $x \in \mathbb{R}^d$.
Define $\rho(x)=e^{\|x\|^4}$, $x \in \mathbb{R}^d$, and $\mu=\rho\,dx$. Then $\rho$
is smooth, strictly positive, and locally bounded away from zero (see
\eqref{bddbelow}). Moreover, $\frac12\nabla\ln\rho(x)=2\|x\|^2x$, $x \in
\mathbb{R}^d$,
and hence
\[
  Lf=\frac12\Delta f+2\|x\|^2\langle x,\nabla
    f\rangle=\frac{1}{2\rho}\operatorname{div}(\rho\nabla f) \quad \text{ for all $f
    \in C_0^{\infty}(\mathbb{R}^d)$}.
\]
It then follows that
\[
  \int_{\mathbb{R}^d}Lf\,d\mu=\frac12\int_{\mathbb{R}^d} \operatorname{div}(\rho\nabla
    f)\,dx=0, \quad \text{ for all $f \in C_0^{\infty}(\mathbb{R}^d)$}.
\]
Thus, $\mu$ is infinitesimally invariant and $L$ is symmetric in
$L^2(\mathbb{R}^d,\mu)$. We now show that $\mu$ is not an invariant measure for the
associated semigroup. The corresponding diffusion satisfies
\[
  dX_t=2\|X_t\|^2X_t\,dt+dW_t
\]
up to its lifetime $\zeta$. To see that this diffusion is explosive, consider
\[
  V(x)=1-\frac{1}{\|x\|^2}, \qquad \|x\|>2.
\]
A direct calculation gives
$LV(x)=4+\frac{d-4}{\|x\|^4}$,
and hence
$LV(x)\geq V(x)$, for all $x \in \mathbb{R}^d$ with $\|x\|>2$. To apply
Khasminskii's explosion criterion in its global form, define
\[
  \widetilde V(x):=
  \begin{cases}
    0, & \|x\|\leq 2,\\[1mm]
    \left(V(x)-\dfrac{3}{4}\right)^4, & \|x\|>2.
  \end{cases}
\]
Then $\widetilde V\in C_b^2(\mathbb{R}^d)$, and $L\widetilde V(x) \geq 4 \widetilde
V(x)$ for all $\|x\|>2$. The same inequality holds trivially on $\{\|x\|\leq 2\}$.
Therefore, Khasminskii's explosion criterion \cite[Theorem~3.6]{Kha12} (cf.
\cite[Remark 1.11(ii)]{St99}) implies that $\mathbb{P}_x(\zeta<\infty)>0$ for every
$x\in\mathbb{R}^d$ with $\|x\|>2$. Consequently, the associated semigroup
$(P_t)_{t>0}$ is not conservative. By \cite[Remark~2.13(i)]{LST22}, $\mu$ is an
invariant measure for $(P_t)_{t>0}$ if and only if the adjoint semigroup of
$(P_t)_{t>0}$ is conservative. Since $(P_t)_{t>0}$ is $\mu$-symmetric, its adjoint
semigroup coincides with $(P_t)_{t>0}$.
Therefore, $\mu$ is not an invariant measure for $(P_t)_{t>0}$.
\end{exam}

\section{Recent local $H^{1,2}$-regularity results} \label{sec3}
The following result, proved in \cite[Theorem~1.1]{Lee25}, establishes local Sobolev
regularity under $VMO_{loc}$ assumptions on the diffusion coefficients for
distributional solutions that are assumed a priori to belong to
$L^2_{loc}(\mathbb{R}^d)$. We state here the special case of
\cite[Theorem~1.1]{Lee25} needed below.

\begin{theo}[\normalfont Special case of {\cite[Theorem~1.1]{Lee25}}]\label{regthm2}
Let $d\geq3$ and suppose that $A=(a_{ij})_{1\leq i,j\leq d}$ is a possibly
non-symmetric matrix of functions such that
\[
  a_{ij}\in VMO_{loc}(\mathbb{R}^d), \qquad \operatorname{div}A\in
    L^d_{loc}(\mathbb{R}^d,\mathbb{R}^d),
\]
and that $A$ is locally uniformly strictly elliptic and locally bounded on
$\mathbb{R}^d$. Let
\[
  \mathbf{H}\in L^p_{loc}(\mathbb{R}^d,\mathbb{R}^d) \qquad \text{for some }p \in (d,
    \infty),
\]
and define
\[
  \mathcal L\varphi=\frac12
    \operatorname{div}(A\nabla\varphi)+\langle\mathbf{H},\nabla\varphi\rangle, \qquad
    \varphi\in C_0^\infty(\mathbb{R}^d).
\]
If $h\in L^2_{loc}(\mathbb{R}^d)$ satisfies $\mathcal{L}^*(h\,dx)=0$, then $h\in
H^{1,p}_{loc}(\mathbb{R}^d)$.
\end{theo}

\noindent
In Theorem~\ref{regthm2}, we considered a divergence-form operator. When rewritten
in non-divergence form, the corresponding result allows the drift coefficient to
belong to $L^d_{loc}(\mathbb{R}^d, \mathbb{R}^d)$. By strengthening the a priori
assumption on the distributional solution from $L^2_{loc}(\mathbb{R}^d)$ to
$L^\infty_{loc}(\mathbb{R}^d)$, one can obtain a regularity result for the
non-divergence-form operator under the weaker assumption that the drift belongs only
to $L^2_{loc}(\mathbb{R}^d, \mathbb{R}^d)$. The following result is a special case
of \cite[Theorem~1.1]{Lee26}.

\begin{theo}[\normalfont Special case of {\cite[Theorem~1.1]{Lee26}}] \label{regthm3}
Let $d\geq2$. Suppose that $A=(a_{ij})_{1\leq i,j\leq d}$ is symmetric,
\[
  a_{ij}\in VMO_{loc}(\mathbb{R}^d), \qquad \operatorname{div}A \in
    L^2_{loc}(\mathbb{R}^d,\mathbb{R}^d),
\]
and that $A$ is locally uniformly strictly elliptic and locally bounded on
$\mathbb{R}^d$. Let
\[
  \mathbf{G}\in L^2_{loc}(\mathbb{R}^d,\mathbb{R}^d),
\]
and define
\[
  L\varphi=\frac12\sum_{i,j=1}^d a_{ij}\partial_i\partial_j \varphi+\langle
    \mathbf{G},\nabla \varphi \rangle, \qquad \varphi\in C_0^\infty(\mathbb{R}^d).
\]
If $h\in L^\infty_{loc}(\mathbb{R}^d)$ satisfies $L^*(h\,dx)=0$, then $h\in
H^{1,2}_{loc}(\mathbb{R}^d)$.
\end{theo}

\section{Recurrence and uniqueness} \label{sec4}
We finally study the uniqueness of locally finite infinitesimally invariant
measures. In this section, we review the main argument of \cite{LT22}, which relates
the uniqueness problem for the stationary Fokker-Planck equation $L^*\nu=0$ to
recurrence of the Markovian dynamics generated by $L$. In \cite{LT22}, the
second-order differential operator $(L,C_0^\infty(\mathbb{R}^d))$ is given by
\eqref{dfoperator}, where \eqref{basicondi} holds, and $A$ is assumed to be locally
uniformly strictly elliptic. Under these assumptions, the existence result of
\cite{BRS12} yields a strictly positive function $\rho\in
H^{1,p}_{loc}(\mathbb{R}^d)\cap C(\mathbb{R}^d)$ such that $\mu=\rho\,dx$ satisfies
$L^*\mu=0$.\\
Starting from $\mu$, the $L^1$-theory of \cite{St99} provides a closed
extension $(L^\mu,D(L^\mu))$ of $(L,C_0^\infty(\mathbb{R}^d))$ on
$L^1(\mathbb{R}^d,\mu)$, which generates a sub-Markovian $C_0$-semigroup of
contractions $(T_t^\mu)_{t>0}$. Moreover, there exist a pointwise regularized
semigroup $(P_t^\mu)_{t>0}$ and a diffusion Hunt process
\[
  \mathbb{M}^\mu=\bigl(\Omega,\mathcal{F},(\mathcal{F}_t)_{t\geq0}, (X_t)_{t\geq0},
    (\mathbb{P}_x^\mu)_{x\in\mathbb{R}^d\cup\{\Delta\}} \bigr)
\]
such that
\[
  T_t^\mu f=P_t^\mu f \qquad \mu\text{-a.e. on }\mathbb{R}^d \quad \text{ and }\quad
    P_t^\mu f(x) = \mathbb{E}_x^\mu[f(X_t)]
\]
for every $f\in\mathcal{B}_b(\mathbb{R}^d)$,
$x\in\mathbb{R}^d$, and $t>0$.
Moreover, $(P^{\mu}_t)_{t>0}$ is strong Feller
(\cite[Proposition \mbox{3.10(ii)}]{LT21b}) and $(T_t^{\mu})_{t>0}$ is strictly
irreducible (\cite[Corollary~\mbox{4.8(i)}]{LT21b}). Thus, the analytically
constructed $L^1$-semigroup admits a pointwise stochastic realization at every
starting point.\\
A fundamental observation in \cite{LT22} is that the dynamics generated by $L$ is
independent of the infinitesimally invariant measure chosen as the reference
measure. Indeed, let $\mu_i=\rho_i\,dx$, $i\in\{1,2\}$ be two locally finite
infinitesimally invariant measures for $(L,C_0^\infty(\mathbb{R}^d))$. Under the
above assumptions, by \cite[Corollaries 2.10, 2.11]{BKR01} we obtain strictly
positive functions $\rho_i\in H^{1,p}_{loc}(\mathbb{R}^d)\cap C(\mathbb{R}^d)$. By
comparing the corresponding local generators on bounded domains and then the
associated resolvents, \cite[Theorem 3.10]{LT22} proves that
\[
  T_t^{\mu_1}f=T_t^{\mu_2}f \qquad \text{a.e. on }\mathbb{R}^d
\]
for every $f\in L^1(\mathbb{R}^d,\mu_1) \cap L^1(\mathbb{R}^d,\mu_2)$ and $t>0$.
Consequently, conservativeness and recurrence are
independent of the choice of the infinitesimally invariant reference measure. Now
assume that $(T_t^\mu)_{t>0}$ is recurrent. Recurrence is preserved
under duality, and hence the dual semigroup $(T_t^{\prime,\mu})_{t>0}$ is also
recurrent. Recurrence further implies that both semigroups are conservative.
Consequently, $\mu$ is not only infinitesimally invariant but also invariant for
$(T_t^\mu)_{t>0}$. Let $\mu_1=\rho_1\,dx$
be another locally finite infinitesimally invariant measure and define
\[
  \widetilde\rho:=\rho+\rho_1, \qquad \widetilde\mu:=\widetilde\rho\,dx.
\]
By linearity, $\widetilde\mu$ is again infinitesimally invariant. Moreover, the
independence of the dynamics from the reference measure
implies that $(T_t^{\widetilde\mu})_{t>0}$ is recurrent. Hence its dual semigroup
$(T_t^{\prime,\widetilde\mu})_{t>0}$ is recurrent as well.\\
Consider the bounded density ratio
\[
  h:=\frac{\rho}{\widetilde\rho} = \frac{\rho}{\rho+\rho_1}.
\]
Since $0 < h < 1$, we have $h\in L^\infty(\mathbb{R}^d,\widetilde\mu)$. Using the
equality of the semigroups associated with $\mu$ and $\widetilde\mu$, together with
invariance of $\mu$, one obtains
\[
  T_t^{\prime,\widetilde\mu}h=h \qquad \widetilde\mu\text{-a.e.}
\]
for every $t>0$ (see \cite[Theorem 3.14]{LT22}). Thus, after passing to the
pointwise realization provided by the associated Hunt process, $h$ can be regarded
as a bounded excessive function for the recurrent dual dynamics. Meanwhile, the
semigroup $(T_t^{\prime,\widetilde\mu})_{t>0}$ is strictly irreducible. Therefore,
the rigidity result of \cite{GT18} for recurrent and strictly irreducible Hunt
processes implies that every excessive function is constant almost everywhere.
Consequently, there exists a constant $c\in(0,1)$ such that $h=c$
$\widetilde{\mu}$-a.e. Thus, it follows that
\[
  \mu_1=\frac{1-c}{c}\mu.
\]
Therefore, recurrence of $(T_t^\mu)_{t>0}$ implies that $\mu$ is the
unique locally finite infinitesimally invariant measure for
$(L,C_0^\infty(\mathbb{R}^d))$, up to multiplication by a positive
constant.\\
The argument reviewed above can be adapted, within the framework of \cite{LST22}, to
coefficient assumptions that are more general than those imposed in \cite{LT22}.
Unlike the setting of \cite{LT22}, however, the presently available regularity
results do not allow us to establish uniqueness among all locally finite
infinitesimally invariant measures. We therefore restrict attention to measures that
are a priori absolutely continuous with respect to Lebesgue measure and whose
densities satisfy an appropriate local integrability condition.\\
Under the respective local integrability assumptions on $h$ stated below,
Theorems~\ref{regthm2} and~\ref{regthm3} imply that $h\in H^{1,2}_{loc}
(\mathbb{R}^d)$ whenever $\nu=h\,dx$ is an infinitesimally invariant measure. This
makes it possible to apply the reference-measure-independence argument of
\cite[Theorem~3.10]{LT22} within the framework of \cite{LST22}. In particular,
\cite[Theorem~3.11 and Proposition~2.39]{LST22} provide an associated Hunt process
and establish the strict irreducibility of the corresponding semigroup. Combining
recurrence with the rigidity of excessive functions for recurrent and strictly
irreducible Hunt processes established in \cite{GT18}, we obtain the following
uniqueness result by an argument analogous to that of \cite[Theorem~3.15]{LT22}.

\begin{theo}\label{thm:recurrence-uniqueness}
Let $d\geq 3$ and let $p\in(d,\infty)$. Let $A=(a_{ij})_{1\leq i,j\leq d}$ and
$C=(c_{ij})_{1\leq i,j\leq d}$ be symmetric and anti-symmetric matrices of
functions, respectively, such that
\[
  a_{ij},c_{ij} \in H^{1,2}_{loc}(\mathbb{R}^d)\cap C(\mathbb{R}^d), \qquad 1\leq
    i,j\leq d.
\]
Assume that $A$ is locally uniformly strictly elliptic and that $\mathbf{H} \in
L^p_{loc}(\mathbb{R}^d,\mathbb{R}^d)$.\\
Assume additionally that
\[
  \operatorname{div}(A+C) \in L^{\frac{pd}{p+d}}_{loc}(\mathbb{R}^d,\mathbb{R}^d),
\]
where the divergence of a matrix is understood column-wise. Define
$(L,C_0^\infty(\mathbb{R}^d))$ by
\[
  Lf=\frac12\operatorname{div}\bigl((A+C)\nabla f\bigr)+\langle\mathbf{H},\nabla
    f\rangle, \qquad f\in C_0^\infty(\mathbb{R}^d).
\]
Let $\mu=\rho\,dx$ be the strictly positive infinitesimally invariant measure for
$(L,C_0^\infty(\mathbb{R}^d))$ constructed in
\cite[Theorem~2.24]{LST22}, and let $(T_t^\mu)_{t>0}$ and $\mathbb{M}^\mu$ denote
the corresponding
sub-Markovian semigroup and associated Hunt process constructed in
\cite[Theorem~3.11]{LST22}. Assume that $\mathbb{M}^\mu$ is recurrent. Then the
following assertions hold.
\begin{enumerate}
\item[\rm (i)]
Assume additionally that
\[
  \operatorname{div}(A+C) \in L^d_{loc}(\mathbb{R}^d,\mathbb{R}^d).
\]
If $\nu=h\,dx$ is an infinitesimally invariant measure for
$(L,C_0^\infty(\mathbb{R}^d))$ with
\[
  h\geq0
  \qquad\text{and}\qquad h\in L^2_{loc}(\mathbb{R}^d),
\]
then there exists a constant $c>0$ such that
\[
  h=c\rho \qquad \text{a.e. on }\mathbb{R}^d.
\]
\item[\rm (ii)]
If $\nu=h\,dx$ is an infinitesimally invariant measure for
$(L,C_0^\infty(\mathbb{R}^d))$ with
\[
  h\geq0 \qquad\text{and}\qquad h\in L^\infty_{loc}(\mathbb{R}^d),
\]
then there exists a constant $c>0$ such that
\[
  h=c\rho \qquad \text{a.e. on }\mathbb{R}^d.
\]
\end{enumerate}
\end{theo}
\begin{proof}
In case \textnormal{(i)}, Theorem~\ref{regthm2} yields $h\in
H^{1,p}_{loc}(\mathbb{R}^d)$. Indeed, the matrix $A+C$ is locally bounded and
belongs to $VMO_{loc}$, and its symmetric part is $A$. In case \textnormal{(ii)},
Theorem~\ref{regthm3} first gives $h\in H^{1,2}_{loc}(\mathbb{R}^d)$, after
rewriting $L$ in non-divergence form and using the anti-symmetry of $C$, and the
known local regularity result (\cite[Theorem 6.6]{LT26}) then implies that $h$
admits a continuous version with the regularity required in the framework of
\cite{LST22}. Consequently, the argument used in the proof of
\cite[Theorem~3.15]{LT22} can be carried out within the framework of \cite{LST22},
yielding $h=c \rho$ a.e. on $\mathbb{R}^d$ for some constant $c>0$.
\end{proof}

\begin{rem}
For related examples of operators with rough coefficients, see
\cite[Example~4.2]{Lee23} and
\cite[Examples~4.2 and~4.3]{Lee26}.
For sufficient conditions ensuring recurrence, see
\cite[Theorem~21]{GT18}.
\end{rem}

\centerline{}
\subsection*{Acknowledgments}
This work was supported by the National Research Foundation of Korea (NRF) grant
funded by the Korea government (MSIT) (RS-2026-25598810) and the Gyeongbuk ANCHOR
system-(Regional Growth Innovation LAB) program through the Gyeongbuk ANCHOR Center,
funded by the Ministry of Education (MOE) and the Gyeongsangbuk-do, Republic of
Korea \mbox{(2026-anchor-15-105)}.

\centerline{}

\centerline{}
\centerline{}
\noindent
Haesung Lee\\
Department of Mathematics and Big Data Science,  \\
Kumoh National Institute of Technology, \\
Gumi, Gyeongsangbuk-do 39177, Republic of Korea, \\
E-mail: fthslt@kumoh.ac.kr, \; fthslt14@gmail.com
\end{document}